\documentclass[11pt]{article}
\usepackage{amsmath,amssymb,amsthm}
\usepackage[letterpaper,margin=1.04in,headheight=15pt,headsep=14pt,footskip=27pt]{geometry}
\usepackage{xcolor}
\definecolor{ink}{HTML}{173F58}
\usepackage[colorlinks=true,urlcolor=ink,linkcolor=ink,citecolor=ink,pdfauthor={Zhang Zhihao and Du Xiaoxiao},pdftitle={Sharp entrywise bounds for affine decompositions with equal prime determinants}]{hyperref}
\newtheorem{thm}{Theorem}
\newtheorem{prop}[thm]{Proposition}
\newtheorem{lem}[thm]{Lemma}

\newcommand{\ZZ}{\mathbb Z}
\newcommand{\QQ}{\mathbb Q}
\newcommand{\RR}{\mathbb R}
\newcommand{\mm}[4]{\begin{pmatrix}#1&#2\\#3&#4\end{pmatrix}}
\newcommand{\Dt}[2]{[#1,#2]}
\newcommand{\gap}{\mathcal D_T}
\newcommand{\sm}[4]{\left(\begin{smallmatrix}#1&#2\\#3&#4\end{smallmatrix}\right)}
\newcommand{\col}[2]{(#1,#2)^{\top}}
\DeclareMathOperator{\tr}{tr}
\newcommand{\authorline}{Zhang Zhihao and Du Xiaoxiao}
\title{Sharp entrywise bounds for affine decompositions with equal prime determinants}
\author{\authorline}
\date{}
\begin{document}
\thispagestyle{plain}
\begin{center}
{\LARGE\bfseries Sharp entrywise bounds for affine decompositions\\[4pt] with equal prime determinants\par}
\vspace{9pt}
{\large\authorline\par}
\end{center}
\begin{abstract}
Let $M$ be a positive integral $2\times 2$ matrix with rows $(a,b)$ and $(c,d)$ and positive determinant. Fix an integer $T>1$. We prove that $nM=X+Y$ admits integral solutions with $TX,TY>nM$ entrywise and equal, bounded, nonnegative determinants for arbitrarily large $n$ exactly when $T^2bc>4(T-1)ad$. For each positive integer $R$, the least $T$ that works uniformly for $1\le\det M\le R$ is $4R+3$.

Under this strict inequality, we construct $X=nF+C_i$ for every sufficiently large $n$ in each residue class $i$ modulo a single period. The common determinant is a prime fixed on each class. At $T=4R+3$ the period, scale threshold and prime bound can be chosen uniformly over the family. The slope $F$ is independent of the class and of the prime cutoff. For every sufficiently large prime $s$, we can choose a family of period $s$ with $F$ of exact denominator $s$. Among affine families with a common slope for each matrix, the sharp uniform bounds at determinant one and $T=7$ are period $41$ and $11$ distinct primes. One construction attains both minima simultaneously. Without the affine requirement, equidistribution under the strict inequality above permits any prescribed positive integer determinant at every sufficiently large scale.
\end{abstract}

\section{The entrywise bound and the affine problem}
Can one split a large multiple of a positive matrix into two integral matrices of equal prime determinant while keeping every entry of both summands a fixed fraction of the corresponding entry of the target? We first ask for bounded determinants along an unbounded sequence of scales. The same criterion will give a single affine rule, with periodic offsets, at every sufficiently large scale.

Throughout, $T>1$ and the determinant cap $R\ge1$ are integers, and positivity and inequalities for matrices are understood entrywise. Write $M=\sm abcd$,
$r=ad-bc>0$, with $a,b,c,d\in\ZZ_{>0}$. A split at scale $n\in\ZZ_{>0}$ consists of integral matrices satisfying
\begin{equation}\label{eq:split}
 X+Y=nM,\qquad \det X=\det Y=p,\qquad TX>nM,\qquad TY>nM .
\end{equation}
Thus $nM/T<X<(1-1/T)nM$. Write $\gap(M)=T^2bc-4(T-1)ad$.

\begin{thm}\label{th:class}
For an integer $T>1$ the following conditions are equivalent.
\begin{enumerate}
\item[(i)] There is a bound $B$ such that for arbitrarily large $n$ one can solve \eqref{eq:split} with $0\le p\le B$.
\item[(ii)] $\gap(M)>0$.
\item[(iii)] There exist $s\in\ZZ_{>0}$ and $F\in M_2(\QQ)$ such that for every integer $L\ge0$ there are bounds $B,N$ and, for each $i\bmod s$, a prime $L<p_i\le B$ and a matrix $C_i\in M_2(\QQ)$ for which
\[
 X=nF+C_i,\qquad Y=n(M-F)-C_i
\]
satisfy \eqref{eq:split} with $p=p_i$ for every $n\ge N$ with $n\equiv i\pmod{s}$.
\end{enumerate}
\end{thm}
In (iii) we choose the period and the slope before the cutoff $L$. The offsets and the primes may depend on $L$ and the class. Both determinants are constant along each class. Comparing quadratic coefficients gives $\det F=\det(M-F)=0$. The entry bounds give $F,M-F\ge M/T$ in the limit, so both slopes have rank one.

\begin{thm}\label{th:uniform}
Let $R\ge1$ be an integer. For the family $1\le\det M\le R$, the least integer $T>1$ for which Theorem~\ref{th:class}(iii) holds with a single period $s(R)$ and bounds $B(R,L),N(R,L)$ is $4R+3$. The same minimum holds if one requires only (i) separately for each $M$.
\end{thm}

\section{Context and proof strategy}
The unrestricted matrix problem has a short algebraic answer. Vaserstein proved that every integral matrix of size two is a sum of two integral matrices of any prescribed common determinant \cite{Vas,Li}. Bloy and Hu treated two prescribed determinants \cite{Bloy,Hu}. Vaserstein's polynomial parametrization of integral matrices of given determinant \cite[Example~8]{Param} concerns a single determinant fiber. Without entrywise bounds there is a simple affine construction. First divide $M$ by the gcd of its entries and absorb that factor into $n$. For the resulting primitive matrix, write $r$ for its determinant. In Smith coordinates the target is $n\operatorname{diag}(1,r)$, and the matrices $\sm n{-p}10$ and $\sm 0p{-1}{nr}$ have determinant $p$. Returning from Smith coordinates preserves the sum and both determinants. The difficulty is to satisfy the entrywise bounds with a single slope across all residue classes.

For fixed $M$, the theorem \texttt{Interior.Rays.fixed\_shape} in \cite{Yue} writes every sufficiently large multiple $nM$ as a sum of two positive integral matrices with the same prime determinant above any prescribed cutoff. The prime is chosen in an interval that grows linearly with $n$. The result \texttt{Interior.Affine.rank\_one\_tail} in \cite{Yue} treats $A+tB$ for a positive integral rank-one direction $B$ when $\det(A+tB)$ is eventually at least eight. It already uses affine formulas on residue classes and Dirichlet's theorem, with bounded but distinct prime determinants. Here the direction $M$ has rank two. Theorem~\ref{th:class}(iii) requires both summands to exceed $nM/T$ entrywise and their common prime to stay bounded as $n$ grows.

A common slope and a single prime can be incompatible. Take $M_*=\sm2111$ and $T=7$. By Proposition~\ref{prop:duke}, which uses the distribution of indefinite binary quadratic forms \cite{ELMV}, we may prescribe one prime if we choose the summands anew at each sufficiently large scale. Proposition~\ref{prop:no} rules this out for an affine family with a common slope, for every $T$. At $T=7$ the exact cost of this constraint is a period of at least $41$ and at least $11$ different primes. Both bounds can be met at once, even uniformly over all positive integral matrices of determinant one (Theorem~\ref{th:star}).

In the first construction we choose a rank-one slope strictly inside the box. The factorizations $p=1\cdot p=p\cdot 1$ give two different congruences for the offset while keeping this slope fixed. For each class at least one congruence admits a prime by Dirichlet's theorem on arithmetic progressions. This construction gives the explicit example in Section~\ref{sec:rigid}. The Smith-coordinate argument in Section~\ref{sec:period} also proves (ii)$\Rightarrow$(iii) directly and allows us to prescribe a large prime period. Both constructions are independent of the equidistribution input used in Proposition~\ref{prop:duke}.

\section{Necessity and the integral boundary}
For positive numbers $b_1,b_2,c_1,c_2$, Cauchy's inequality gives
\[
 4\min(b_1c_1,b_2c_2)\le
 (\sqrt{b_1c_1}+\sqrt{b_2c_2})^2\le(b_1+b_2)(c_1+c_2).
\]
Consequently, two positive matrices with the same determinant $e$ and sum $kM$ satisfy $4e>-k^2bc$. Indeed one off-diagonal product is at most $k^2bc/4$ and the corresponding diagonal product is positive.

\begin{lem}\label{lem:bound}
If \eqref{eq:split} holds and $H$ is an integer exceeding all entries of $M$, then
\begin{equation}\label{eq:margin}
4((T-2)nH-1)ad < (nH)^2\gap(M)+4(TH)^2p .
\end{equation}
\end{lem}
\begin{proof}
Put $A=TH$ and $j=nH+1$. The matrices $AX-jM$ and $AY-jM$ are positive since $TX-nM$ and $TY-nM$ have integral entries at least one. Their sum is $(nA-2j)M$. Expanding $\det(nM-X)=\det X$ gives $\tr(\operatorname{adj}(M)X)=nr$. The same identity holds for $Y$, so both transformed determinants equal $A^2p-j(nA-j)r$. Apply the preceding inequality and use $4j(nA-j)+(nA-2j)^2=n^2A^2$.
\end{proof}

For $T=2$ the strict bounds contradict the sum. For $T\ge3$, inequality \eqref{eq:margin} forces $p$ to grow at least linearly when $\gap(M)=0$ and at least quadratically when $\gap(M)<0$. This proves (i)$\Rightarrow$(ii). The equality case occurs, for instance, at $M=\sm3243$ and $T=3$. Replacing $j$ by $nH$ would miss the linear term.

\section{An interval of admissible directions}
We now assume (ii), hence $T\ge3$. It suffices first to consider primitive $M$, meaning that its four entries have gcd one. Write $M=[U,V]$ with $U=\col ac$, $V=\col bd$. For two columns $v,w$ write $\Dt vw$ for the matrix with those columns and $\det[v,w]$ for its determinant.

Choose positive integers $m,\ell$ such that $\gcd(m,b\ell)=1$, the column $W=mU-\ell V=\col{w_1}{w_2}$ is positive and
\begin{equation}\label{eq:I}
 I=\left(\frac{d}{Tw_2},\ \frac{T\ell b-ma}{T\ell w_1}\right)
\end{equation}
is nonempty. Here is an explicit choice. For $t=bTc$ take
\[
 m=1+2t(T-1)d,\qquad \ell=tTc.
\]
Then $b\ell=t^2$, $w_2=c+t(T-2)cd>0$ and $dw_1=mr+bw_2>0$. The numerator for comparing endpoints simplifies to
\begin{align*}
 (T\ell b-ma)w_2-\ell dw_1
 &= Tm\ell bc-m^2ac-(T-1)\ell^2bd\\
 &= c\big((T-1)t^2d\,\gap(M)+t\,\gap(M)-a\big).
\end{align*}

This is positive since $\gap(M)\ge1$ and $a<T^2bc/(4(T-1)d)<(T-1)t^2d$.

For $\rho\in I$ put $V_0=V-\rho W$ and
\begin{equation}\label{eq:F}
 F=[(\ell/m)V_0,V_0].
\end{equation}
The upper endpoint gives $(V_0)_1>ma/(T\ell)>0$. Since $w_1/b>w_2/d$, the second-column fractions $1-\rho w_j/V_j$ are positive and increasing in $j$. To obtain the first-column fractions multiply them by $\ell V_j/(mU_j)$, again increasing in $j$ and strictly between zero and one. Thus the smallest fraction of $F$ is at $(1,1)$ and exceeds $1/T$. The largest is at $(2,2)$ and is below $1-1/T$ by the lower endpoint. Thus both $F$ and $M-F$ lie strictly above $M/T$. The complement also has rank one, since $M-F=[(1+\rho\ell)W/m,\rho W]$.

\section{A direction independent of the prime}
Write $W=u e$ with $e$ primitive and $u>0$. Complete $e$ to an integral basis $e,f$ with $\det[e,f]=1$. Set
\[
 V=w e+H f,\qquad H=\det[e,V]>0,\qquad h=\gcd(u,H),\quad u=hA,\quad H=hD.
\]
Then $uH=mr$ and $\gcd(m,u)=1$ since $u\mid ma-\ell b$. In particular $m\mid H$. Also $\gcd(w,h)=1$. Indeed any prime dividing both divides $V$ and $W$, so would divide $U$ as well. By definition $A$ and $D$ are coprime.

\begin{lem}\label{lem:direction}
There exist integers $s,K,Z$ with $s>0$, $K/s\in I$,
\[
 HZ+uK=sw,\qquad \gcd(mKZ,s)=1,
\]
such that for every integer $i$ at least one of
\begin{equation}\label{eq:units}
 (iH+K)Z,\qquad m-iHZ
\end{equation}
is a unit modulo $s$.
\end{lem}
\begin{proof}
Let $\epsilon=2$ if $h$ is even and $A,D$ are odd, and let $\epsilon=1$ otherwise. We first solve
\begin{equation}\label{eq:crt}
 Dz+Ak=\epsilon w,\qquad \gcd(zk,h)=1.
\end{equation}
Start from a B\'ezout solution and vary it by $(A,-D)$ times an integer. At an odd prime dividing $h$, each varying coordinate excludes one residue and a constant coordinate is forced to be nonzero. At $2\mid h$ the choice of $\epsilon$ makes the right side congruent to $D+A$ modulo two, so $(1,1)$ is admissible. Since $A,D$ are coprime the varying solutions exhaust this line locally. Apply the Chinese remainder theorem.

Put $S=h\epsilon$. Choose a prime $P>\max(6,m,SA,SD)$ so large that $P|I|>4D$, where $|I|$ denotes interval length. Define
\[
 s=SP,\qquad Z=Pz-SA j,\qquad K=Pk+SD j .
\]
Then $HZ+uK=sw$. As $j$ increases by one, $K/s$ increases by $D/P$. Hence four consecutive values of $j$ give $K/s\in I$. Modulo $P$ the polynomial $j(m+KZ)$ is a cubic with nonzero leading coefficient $-S^2AD$. Choose one of the four integers at which it does not vanish. Now $K,Z$ are units modulo $P$, as they already are modulo $S$ by \eqref{eq:crt}. Also $m$ is a unit modulo $s$.

Every prime dividing $S$ divides $H$, hence both expressions in \eqref{eq:units} are units modulo $S$. Their sum is $m+KZ$, a unit modulo $P$, so at least one is a unit modulo $s$.
\end{proof}

Choose the parameters once and put
\[
 x=Z e+s f,\qquad \rho=K/s .
\]
Then $\det[e,x]=s$, $\det[V,x]=uK$ and $sV=Hx+KW$. In particular $V_0=Hx/s$ and $x$ is positive. Thus \eqref{eq:F} fixes one slope before we choose a residue class or a determinant prime.

\section{The affine formula}
Fix a cutoff $L$ and a class $i\bmod s$. Choose a prime $p>L$ and a factorization $p=tq$ as follows.
\begin{center}
\begin{tabular}{lll}
\hline
Unit used & $(t,q)$ & Congruence modulo $s$\\
\hline
$(iH+K)Z$ & $(1,p)$ & $mp\equiv(iH+K)Z$\\
$m-iHZ$  & $(p,1)$ & $KZp\equiv m-iHZ$\\
\hline
\end{tabular}
\end{center}
Lemma~\ref{lem:direction} and Dirichlet's theorem ensure that one choice is possible. For $n\equiv i\pmod s$ both rules give $(nH+tK)Z\equiv mq\pmod s$. Define
\begin{equation}\label{eq:formula}
 v=\frac{(nH+tK)x-mq e}{s},\qquad
 X=\left[\frac{t x+\ell v}{m},v\right],\qquad Y=nM-X .
\end{equation}

\paragraph{Integrality.}
Since $x\equiv Ze\pmod s$, $v$ is integral. Taking determinants with $x$ in $mU=u e+\ell V$ gives
$m\det[U,x]=u(s+\ell K)$, so $m\mid s+\ell K$. As $m\mid H$,
\[
 s(tx+\ell v)=\big(t(s+\ell K)+\ell nH\big)x-\ell mq e\equiv0\pmod m .
\]
Cancel $s$ modulo $m$ to get integrality of $X$.

\paragraph{Determinants.}
The column transformation $[A',B']\mapsto[mA'-\ell B',B']$ multiplies the determinant by $m$. The transformed $X$ has columns $tx,v$ and determinant $tmq=mp$. For the complement,
\[
 s(nV-v)=K(nW-tx)+mq e,\qquad
 \det[nW-tx,e]=ts .
\]
Its transformed determinant is also $mp$.

\paragraph{Strict bounds.}
The linear coefficient of $v$ in $n$ is $Hx/s=V_0$. Thus $X=nF+C_i$ with a constant rational matrix $C_i$. Section~4 gives a strict positive margin for both leading coefficients. For example, set
\[
 \eta=\min_{j,k}\big\{F_{jk}-M_{jk}/T,\ (M-F)_{jk}-M_{jk}/T\big\}>0 .
\]
Any positive integer $N>\max_{i,j,k}|(C_i)_{jk}|/\eta$ works. Take $B=\max_i p_i$.

For $M=gM_0$ with $M_0$ primitive use the construction at scale $gn$ for $M_0$. We have $\gap(M)=g^2\gap(M_0)$. Multiply the slope by $g$ and use the class $gi\bmod s$. This proves (ii)$\Rightarrow$(iii). Taking $L=0$ proves (iii)$\Rightarrow$(i), completing Theorem~\ref{th:class}.

\section{The uniform optimum}
For $T=4R+3$ we have
\[
 \gap(M)=(T-2)^2bc-4(T-1)r\ \ge\ (4R+1)^2-4(4R+2)R=1 .
\]
Uniformity still requires work, since a determinant bound leaves the entries unbounded.

The reduction below uses the same reflections and reversible additions as the finite descent in \cite{Yue}. There the entry floors lead to a finite core and separate infinite families. Here positivity alone suffices during descent. We obtain a box of side $R+1$ and transport the slope and all offsets when reversing the steps.

\begin{proof}[Proof of Theorem~\ref{th:uniform}]
If $b>a$ then $d>c$, so we may subtract the first column from the second. Transposition and reflection across the other diagonal give the corresponding reductions whenever $\max(b,c)>\min(a,d)$. They preserve determinant, and each subtraction decreases the sum of the entries. Stop when $b,c\le\min(a,d)$. In that case, with $A=\max(a,d)$ and $D=\min(a,d)$, we have $r\ge D(A-D)$. If $A>D$ this is at least $A-1$ since $(D-1)(A-D-1)\ge0$. If $A=D$, positivity of $r$ gives $bc\le A(A-1)$ and $r\ge A$.

Thus every reduced matrix lies in the finite box $[1,R+1]^4$. Take a common multiple of the periods chosen for the eligible matrices in that box, then for each cutoff take maxima of the bounds over the box. Reversing a subtraction adds two columns. Such additions and the two reflections act linearly on both summands, preserve their determinants and preserve strict entrywise comparisons. In particular they transport $F$ independently of $L$ and $i$.

For the reverse inequality take $M_R=\sm{R+1}111$, whose determinant is $R$. When $2\le T\le4R+2$,
\[
 -\gap(M_R)=4R+(T-2)(4R+2-T)\ge4R .
\]
Even (i) fails by Theorem~\ref{th:class}. In fact applying the off-diagonal inequality directly to $TX-nM_R,TY-nM_R$ gives $T^2p>Rn^2$.
\end{proof}

\section{A fixed prime and a fixed slope}\label{sec:rigid}
Consider $M_*=\sm2111$ and $T=7$. A small instance of the construction uses
\[
 m=5,\quad \ell=3,\quad e=\col72,\quad H=5,\quad
 s=41,\quad K=3,\quad Z=24,\quad x=\col47 .
\]
Indeed $x=24e+41\col{-4}{-1}$, $\det[e,x]=41$ and $\det[V,x]=3$. The slope equals
\[
 F=\frac1{41}\mm{12}{20}{21}{35}.
\]
The smallest entry fraction of either leading matrix is $6/41>1/7$. The congruence $5p\equiv 120i+72\bmod 41$ supplies all classes except $i=24$, where $72p\equiv5-120i\bmod41$ works instead. In that class one may take $p=103$ for $L=101$. At $n=15153$ formula~\eqref{eq:formula} gives
\[
 X=\mm{4535}{7421}{7937}{12988},\qquad Y=\mm{25771}{7732}{7216}{2165} .
\]
Both determinants equal $103$. The strict inequality at the bottom right of $Y$ has just two units to spare after multiplication by seven.

\begin{prop}\label{prop:no}
Fix $M_*$ and an integer $T>1$. Even at $L=0$, no affine family in Theorem~\ref{th:class}(iii) can use the same prime for every class.
\end{prop}
\begin{proof}
Suppose that one prime $p$ works. Put $G=XM_*^{-1}=nE+B_i$, so $G$ is integral. The determinant equations give $\det G=\det(nI-G)=p$ and hence $\tr G=n$. Comparing coefficients on an infinite class gives $\tr E=1$ and $\det E=0$. Thus $E$ is a rational projection.

Choose primitive integral vectors $u,v$ spanning the image and kernel of $E$. This basis need not be unimodular. In it $E=\operatorname{diag}(1,0)$. The coefficient of $n$ in $\det(nE+B_i)$ is the lower right entry of $B_i$ and must vanish. Since $\tr B_i=0$, its upper left entry vanishes too. Write $B_i u=k_i v$ and $B_i v=l_i u$. Taking $n$ in the class, $Gu-nu$ and $Gv$ are integral. An integral vector in the rational span of a primitive vector has integer coefficient by B\'ezout's identity. Thus $k_i,l_i$ are integers. Now $k_i l_i=-p$, which allows at most four ordered pairs. Thus at most four offsets occur in the original coordinates as well.

Among any five consecutive sufficiently large scales two use the same offset. Subtraction shows that $jF$ is integral for some $1\le j\le4$. Write it as $\sm xyzw$. Since both slopes are strictly positive, $1\le y,z,w\le j-1$. The equations $\det F=\det(M_*-F)=0$ give
\[
 x=j+y+z-2w,\qquad (y-w)(z-w)=w(j-w).
\]
The second identity is impossible. If $y,z>w$, the two factors on the left lie between $1$ and $j-w-1$. For $j-w\le2$ their product is at most $1$ if both exist, whereas the right side is then at least $2$. For $j-w=3$ we have $w=1$, and two factors in $\{1,2\}$ cannot have product $3$. The case $y,z<w$ follows on replacing $(y,z,w)$ by $(j-y,j-z,j-w)$. All other cases have nonpositive left side.
\end{proof}

\section{Prescribing one determinant without a common slope}\label{sec:duke}
The preceding obstruction concerns compatibility across scales. For ordinary existence the determinant may even be prescribed. We use only the unrestricted open-set consequence of equidistribution and give the congruence argument separately.

\begin{prop}\label{prop:duke}
Suppose $\gap(M)>0$ and $T>1$ is an integer. Fix any positive integer $p$. For every sufficiently large $n$ there is a split \eqref{eq:split} with this $p$.
\end{prop}
\begin{proof}
It suffices to treat primitive $M$, by applying that case at scale $gn$ when the content is $g$. We now take $M$ primitive, so $r=\det M$ refers to the reduced matrix. Write
\[
 M=P D Q,\qquad D=\operatorname{diag}(1,r),\qquad
 P,Q\in\mathrm{GL}_2(\ZZ),\quad\det(PQ)=1
\]
in Smith form. We impose positivity only after returning to the original coordinates.

\paragraph{The form and its sign.}
In Smith coordinates the equality of determinants forces the bottom right entry to be $r(n-u)$ if the top left entry is $u$. Thus we need
\[
 X'=P^{-1}XQ^{-1}=\mm ux y{r(n-u)},\qquad ru(n-u)-xy=p.
\]
Associate the form $A\xi^2+B\xi\eta+C\eta^2$ with
\begin{equation}\label{eq:sign}
 [A,B,C]=[x,r(n-2u),-ry],\qquad
 B^2-4AC=r^2(n-2u)^2+4rxy=(rn)^2-4rp=:d_n .
\end{equation}
Conversely a form of discriminant $d_n$ satisfying
\begin{equation}\label{eq:level}
 B\equiv rn\pmod{2r},\qquad C\equiv0\pmod r
\end{equation}
gives integers $x=A$, $u=(rn-B)/(2r)$ and $y=-C/r$. Substitution into \eqref{eq:sign} recovers both determinants. For $n>2p$,
$(rn-1)^2<d_n<(rn)^2$. Thus $d_n$ is positive and nonsquare, $d_n\equiv 0$ or $1\bmod 4$, and $d_n\to\infty$.

\paragraph{The distribution input.}
Let $\mathcal H=\{(A,B,C)\in\RR^3:B^2-4AC=1\}$ and let $\mathcal R(d)$ be the set of all primitive integral coefficient triples of discriminant $d$. We use the following consequence of \cite[\S2.4.2, Theorem 2.3 and the calculation following it]{ELMV}. For every nonnegative $f\in C_c(\RR^3)$,
\begin{equation}\label{eq:tests}
 \frac{1}{V_d}\sum_{q\in\mathcal R(d)} f(q/\sqrt d)
 \longrightarrow \int_{\mathcal H} f\,d\mu
\end{equation}
as $d$ tends to infinity through positive nonsquare discriminants, including nonfundamental ones. Here $V_d$ is the total orbit volume in that theorem and $\mu$ is the corresponding locally finite invariant measure of full support on $\mathcal H$. The measure correspondence in \cite{ELMV} passes from the closed orbits to the counting measure on \emph{all} normalized primitive triples. For each $d$ the sum has only finitely many nonzero terms, since the scaled lattice is discrete.

For any nonempty relatively open subset of $\mathcal H$, take an ambient open set cutting it out and a nonnegative compactly supported continuous function supported there and positive at a point of the surface. Its integral is positive, so the sum in \eqref{eq:tests} is eventually positive. In particular the chosen set contains a normalized primitive form for every sufficiently large $d_n$. This step imposes no condition modulo $2r$.

\paragraph{A finite set of corrections.}
For a primitive form $f$, take $u_1,v_1\in\{0,\ldots,r-1\}$ so that
\[
 A'=f(1-u_1v_1,v_1),\qquad \gcd(A',r)=1.
\]
For each prime dividing $r$, at least one of $(1,0),(1,1),(0,1)$ has nonzero value by primitivity. These are the first columns of
\[
 H(u_1,v_1)=\mm{1-u_1v_1}{-u_1}{v_1}1
\]
for $(u_1,v_1)=(0,0),(0,1),(1,1)$ respectively. Apply the Chinese remainder theorem in both parameters and reduce modulo $r$. Write $[A',B',C']$ for the coefficients after this substitution. Since $(B')^2\equiv (rn)^2\bmod 4$, the difference $rn-B'$ is even. We can choose $0\le t<r$ with $A't\equiv(rn-B')/2\bmod r$. The further substitution $(\xi,\eta)\mapsto(\xi+t\eta,\eta)$ gives $B''=B'+2A't$ and $C''=C'+B't+A't^2$. Now
\[
 4A'C''=(B'')^2-d_n\equiv0\pmod{4r}
\]
so $r\mid C''$. This also covers $r=1$. The resulting set $\mathcal C$ of transformations has at most $r^3$ elements and is independent of $n$.

\paragraph{Returning to the desired open set.}
For a nonempty relatively open $\mathcal U\subset\mathcal H$, let
\[
 \mathcal V=\{f\in\mathcal H:f\circ g\in\mathcal U
      \text{ for some }g\in\Gamma(2r)\},
 \qquad
 \Gamma(2r)=\{g\in\mathrm{SL}_2(\ZZ): g\equiv I\bmod 2r\}.
\]
This union of open sets is dense. To see this, write $[x,y]=x_1y_2-x_2y_1$ for the determinant of two rows. For $[x,y]\ne0$ put
\[
 \Phi(x,y)=\frac{(x_1y_1,\ x_1y_2+x_2y_1,\ x_2y_2)}{[x,y]} .
\]
The map is continuous, unchanged by independent nonzero rescalings, and satisfies $\Phi(xg,yg)=\Phi(x,y)\circ g$ for $\det g=1$. Its image is $\mathcal H$. Indeed, for $(A,B,C)\in\mathcal H$ with $A\ne0$ take the rows $(2A,B-1),(2A,B+1)$. For $A=0$ take $(1,C),(0,1)$ if $B=1$ and $(0,1),(1,-C)$ if $B=-1$.

Given another nonempty relatively open set $\mathcal W$, choose
$\Phi(x,b)\in\mathcal W$ and $\Phi(a,y)\in\mathcal U$ with $a,b$ nonparallel integral rows. This is possible by perturbing $a$ off the line of $b$ if necessary, approximating both rows by rational ones and clearing denominators. For an integral row $v$ define $H_v(k)$ by
\[
 xH_v(k)=x+k[x,v]v .
\]
It has determinant one, inverse $H_v(-k)$ and belongs to $\Gamma(2r)$ for $k\in2r\ZZ$. Set $g_k=H_b(k)H_a(k)$. As $k$ tends to $+\infty$ through these multiples, expansion gives
\[
 k^{-2}xg_k\longrightarrow [x,b][b,a]a,\qquad
 k^{-2}yg_k^{-1}\longrightarrow [y,a][a,b]b .
\]
Both limits are nonzero. Hence $\Phi(x,yg_k^{-1})\in\mathcal W$ and its transform $\Phi(xg_k,y)\in\mathcal U$ for all sufficiently large $k$. This proves density.

Each correction acts by a homeomorphism. Thus
$\bigcap_{h\in\mathcal C}\{f\in\mathcal H:f\circ h\in\mathcal V\}$
is a fixed dense open set. Apply \eqref{eq:tests} there first. For the resulting integral form choose the correction $h$ giving \eqref{eq:level}. Its normalized transform belongs to $\mathcal V$, so a further substitution in $\Gamma(2r)$ puts it in $\mathcal U$ while preserving every coefficient modulo $2r$. This order of choices avoids a distribution hypothesis at level $2r$.

\paragraph{A fixed neighborhood with strict margins.}
Choose $\alpha\in(0,1/2)$ by $4\alpha(1-\alpha)ad=bc$. Since $T\ge3$ and $\gap(M)>0$, we have $1/T<\alpha$. Both
\[
 X_0=\mm{\alpha a}{b/2}{c/2}{(1-\alpha)d}
 \quad\mathrm{and}\quad M-X_0
\]
have rank one and strict margins. Write $P^{-1}X_0Q^{-1}=\sm{u_0}{x_0}{y_0}{r(1-u_0)}$. The two vanishing determinants give the displayed lower right entry and $ru_0(1-u_0)=x_0y_0$. Thus $z_0=(x_0/r,1-2u_0,-y_0)$ lies on $\mathcal H$. For $z=(z_1,z_2,z_3)=[A,B,C]/\sqrt{d_n}$ and $\beta=\sqrt{d_n}/n$ the inverse map reads
\[
 \frac{X}{n}=P\mm{(1-\beta z_2/r)/2}{\beta z_1}
 {-\beta z_3/r}{(r+\beta z_2)/2}Q .
\]
At $(r,z_0)$ the right side equals $X_0$. The inverse image of the strict box contains a product of neighborhoods $J\times\mathcal U$ of that point by continuity. Since $\beta=\sqrt{r^2-4rp/n^2}\to r$, this same $\mathcal U$ works for every sufficiently large $n$. The corrected form constructed above now yields the required split.
\end{proof}
The finite reduction in Theorem~\ref{th:uniform} makes this threshold uniform for fixed $R,p$ at $T=4R+3$. Indeed, take the maximum over the reduced matrices and transport the splits by reversing the reductions. Proposition~\ref{prop:no} shows why this does not supply the affine assertion.

\section{Prescribing the prime period}\label{sec:period}
Two denominators occur in this problem. The integer $T$ specifies the entry bounds. For a rational matrix $F$ write $\operatorname{den}(F)$ for the least positive integer $d$ such that $dF$ is integral. Every period $s$ for a family with slope $F$ is a multiple of $\operatorname{den}(F)$, since $X(n+s)-X(n)=sF$ within each class.

\begin{prop}\label{prop:period}
Let $T>1$ be an integer and suppose $\gap(M)>0$. For every sufficiently large prime $s$ there is a family as in Theorem~\ref{th:class}(iii) with period $s$ and $\operatorname{den}(F)=s$.

For every positive integer $R$, take $T=4R+3$. One threshold $s_0(R)$ works for all $M$ with $1\le\det M\le R$. For primes $s>s_0(R)$ the bounds $B,N$ may be chosen in terms of $R,s,L$ alone. The slopes $F(M,s)$ can be chosen simultaneously for all such caps $R$, independently of $L$ and the residue class.
\end{prop}

\begin{proof}
First suppose $M$ primitive and write $M=PDQ$ as in Section~\ref{sec:duke}. The argument uses the real split $X_0,M-X_0$ from that section and is independent of equidistribution. Put
\[
 E=P^{-1}X_0Q^{-1}D^{-1}.
\]
Since $\det E=\det(I-E)=0$, the eigenvalues are $0,1$. Thus $E$ is the projection onto its image along its kernel. For representatives $u,v$ of two distinct lines the corresponding projection is $[u,v]\operatorname{diag}(1,0)[u,v]^{-1}$. It varies continuously with the lines. Choose disjoint neighborhoods of the image and kernel so that every such projection $E'$ gives $PE'DQ$ and $P(I-E')DQ$ strictly above $M/T$.

\paragraph{The image line is chosen once.}
Choose a finite slope interval $(a_1,b_1)$ in the image neighborhood, even if the initial line is vertical. Take a prime $x>r$ with $x(b_1-a_1)>2r$. At least one of the consecutive integers
\[
 \lfloor a_1x/r\rfloor+1,\qquad \lfloor a_1x/r\rfloor+2
\]
is prime to $x$. Choose such an integer $y$. Then $a_1x<ry<b_1x$. Thus $u=(x,ry)^\top$ is primitive. Fix $v_0=(z_0,w_0)^\top\in\ZZ^2$ with $xw_0-ryz_0=1$.

\paragraph{The kernel line varies with the period.}
The directions of $v_0+\tau u$ run through all lines except $\RR u$, since a vector off $\RR u$ can be rescaled to have $v_0$-coefficient one. Fix a bounded open interval $(a_2,b_2)$ mapped into the kernel neighborhood. For every prime
\[
 s>\max\{6,r,4/(b_2-a_2)\}
\]
the four consecutive integers starting at $\lfloor sa_2\rfloor+1$ lie in $(sa_2,sb_2)$ and are distinct modulo $s$. At most three are roots of $j(1-rj^2)$ modulo $s$. Choose a nonroot and put
\[
 v=(z,w)^\top=sv_0+ju,\qquad \det[u,v]=s .
\]
This fixes both lines before any cutoff or residue class is given.

\paragraph{The two placements of the prime.}
Write
\[
 A=[u,v],\qquad B_0=\mm{w}{-rz}{-y}{x}.
\]
Direct multiplication gives $\det A=\det B_0=s$ and $ADB_0=sD$. For $p=tq$ set
\[
 X'=\frac1s A\mm n{-q}t0 B_0,\qquad
 Y'=\frac1s A\mm 0q{-t}{nr} B_0.
\]
Their sum is $nD$ and both determinants equal $p$. Since $B_0=sD^{-1}A^{-1}D$, the coefficient of $n$ in $X'$ is $E'D$, where $E'$ projects onto $u$ along $v$.

Modulo $s$, we have $v\equiv ju$ and the first row of $B_0$ is $-rj$ times the second. The numerator of $X'$ therefore vanishes modulo $s$ if $rj(n+tj)+q\equiv0$. On each class $i\bmod s$ use the following rule.
\[
\begin{array}{c|c|c}
 & (t,q)&p\bmod s\\ \hline
 i\not\equiv-j &(1,p)& -rj(i+j)\\
 i\equiv-j &(p,1)& -(1+rji)(rj^2)^{-1}
\end{array}
\]
The numerator in the second row is a unit because $1+rji\equiv1-rj^2\ne0$. In each case Dirichlet's theorem supplies a prime above $L$. The resulting integral matrices $PX'Q,PY'Q$ have the required determinants. Their strict leading margins absorb the finitely many offsets as in Section~6.

\paragraph{Exact denominator.}
Write $U=sE'D=u(w,-rz)$ for the integral numerator. The integral row $\lambda=(w_0,-z_0)$ and column $h=(rz_0,w_0)^\top$ give
\[
 \lambda u=1,\qquad \lambda U h=r(wz_0-zw_0)=-rj .
\]
Since $s\nmid rj$, the entries of $U$ cannot all be divisible by $s$. The unimodular factors $P,Q$ preserve this property. Consequently $F=PUQ/s$ has exact denominator $s$.

\paragraph{Content and uniformity.}
For $M=gM_0$ with $M_0$ primitive, apply the construction at scale $gn$ with $s>g$. The slope becomes $gF_0$, which still has denominator $s$ because $s$ is prime. The residue is $gi\bmod s$.

Fix $R$ and take $T=4R+3$. Apply the preceding choices separately to each eligible matrix in the finite box of Theorem~\ref{th:uniform}. Take the maximum of their period thresholds, including the content bounds, to obtain $s_0(R)$. Fix any prime $s>s_0(R)$ and only then take maxima of $B,N$ over that box at the given $L$. Reversing the reductions preserves the strict inequalities. Each reverse operation is integral with integral inverse, so it also preserves the exact denominator.

This first gives families for a fixed cap. For each integer $k\ge1$ make these choices once at cap $k$, with period threshold $\sigma(k)$. For $M$ of determinant $k$ always use its family at $T=4k+3$. Positivity preserves both strict inequalities when $T$ is increased to $4R+3$ for $R\ge k$. Take $s_0(R)=\max_{1\le k\le R}\sigma(k)$. For a fixed prime $s>s_0(R)$ and cutoff $L$, take the respective maxima of $B$ and $N$ over the same $k$. Thus changing $R$ never requires a new slope for a given $M,s$.
\end{proof}

The period $s$ is minimal for the constructed slope. We minimize over all slopes for $M_*$ at $T=7$ in Section~\ref{sec:star}. The determinant prime is chosen separately on each class, as allowed by Theorem~\ref{th:class}(iii).

\subsection*{A second proof in the original columns}
Here is an alternative derivation of Proposition~\ref{prop:period} used in the formal proof. The period in Lemma~\ref{lem:direction} takes the form $h\epsilon P$. It suffices to make $W$ primitive, since then $u=h=\epsilon=1$.

Start with primitive $M=[U,V]$ and the pair $m,\ell$ of Section~4. Choose a negative integer $z$ so that $U-zV$ is nonzero modulo every prime divisor of $r$. For each such prime, either $U$ or $U-V$ is nonzero modulo that prime by primitivity. The Chinese remainder theorem gives $z$. For large positive multiples $k$ of $r(\ell-mz)$ set
\[
 m'=km+1,\qquad \ell'=k\ell+z,\qquad W'=m'U-\ell' V.
\]
Then $m',\ell'$ are coprime. A common prime divisor would divide $m'\ell-m\ell'=\ell-mz$, hence $k$, contradicting $m'\equiv1$ modulo that prime. If a prime divided both entries of $W'$, taking determinants with $U,V$ would make it divide both $\ell'r$ and $m'r$, hence $r$. This contradicts $W'\equiv U-zV$ modulo that prime.

Since $(m'/k,\ell'/k)\to(m,\ell)$, positivity and the strict homogeneous inequality comparing the endpoints of \eqref{eq:I} persist for large $k$. Fix such a pair. The original condition $\gcd(m,b\ell)=1$ served to ensure $\gcd(m,u)=1$, automatic now. Relabel the new pair as $m,\ell$ and apply Lemma~\ref{lem:direction} with auxiliary prime $P=s$ for each sufficiently large prime $s$. In the notation of Section~5, $sV_0=Hx$ with $x\equiv Ze\bmod s$. Since $s>H$, $Z$ is a unit and $e$ is primitive, $Hx$ is nonzero modulo $s$. Thus the second column already forces denominator $s$. The content and uniformity arguments above finish the proof.

\section{Sharp period and prime count at determinant one}\label{sec:star}
\begin{thm}\label{th:star}
For $M_*=\sm2111$ at $T=7$, every family in Theorem~\ref{th:class}(iii) has period at least $41$ and uses at least $11$ distinct primes at each cutoff. Both lower bounds hold even if a family is required at just one cutoff.

Both bounds are attained simultaneously and uniformly for the class $\det M=1$. For every cutoff $L$ one can use the same assignment of primes to the $41$ residue classes and the same scale threshold for every such $M$. The slope can be chosen as a function of $M$ alone.
\end{thm}

\begin{proof}
For $M_*$ we first show that every admissible slope $F$ has denominator at least $41$.
Suppose $1\le j\le40$ and $jF=\sm xyzw$ is integral. The limiting bounds allow equality. They give
\[
 j\le 7t\le 6j\quad(t=y,z,w),\qquad 2j\le 7x\le12j .
\]
As in Proposition~\ref{prop:no}, $x=j+y+z-2w$ and $(y-w)(z-w)=w(j-w)>0$. Exchanging summands and transposing if necessary, put $0<u=y-w\le v=z-w$. We have $uv=w(j-w)<(j-w)^2$ and $x=j+u+v$. Thus $w<j/2$ and
\[
 4w(j-w)\le (u+v)^2\le\lfloor5j/7\rfloor^2,\qquad
 \frac17\le\frac wj\le\frac{7-2\sqrt6}{14}<\frac8{53}.
\]
In particular $1\le w\le6$. The integers $53w/8<j\le\min(7w,40)$ other than $7w$ give only $(w,j)=(3,20),(4,27),(5,34),(6,40)$. In these four cases the left side of the first inequality exceeds the rightmost square by $8,7,4,32$, respectively. For $j=7w$, the conditions $uv=6w^2$ and $u+v\le5w$ give $2w\le u\le\sqrt6\,w$. For $w=1,2,3,4,5$ the only divisor of $6w^2$ in this interval is $2w$ in each case. Thus $v=3w$. Taking the complement and transposing gives
\[
 F=\tfrac17\mm2346 .
\]

On the zero class of the actual period, $nF$ is integral, so the offset $C=\sm hk\ell m$ is integral. The strict bounds at the two diagonal entries give $h>0$ and $m<0$. Vanishing of the linear terms in the two determinant polynomials gives
\[
 4k+3\ell=6h+2m,\qquad k+\ell=h+2m .
\]
Consequently $k=3h-4m$, $\ell=-2h+6m$ and $\det C=(3h-8m)(2h-3m)$. Both factors exceed one, contradicting primality of the constant determinant.

\paragraph{Counting offsets.}
Every period clears the slope denominator, proving the first lower bound. The offsets in any $41$ consecutive sufficiently large scales are pairwise distinct, since a repeated offset would clear the slope denominator by a difference at most $40$. The factorization argument in Proposition~\ref{prop:no} allows at most four offsets per prime. Hence at least $11$ distinct primes occur.

\paragraph{A covering by eleven primes.}
Use the parameters of Section~\ref{sec:rigid}. For $tq=p$ formula~\eqref{eq:formula} becomes
\[
 41X=n\mm{12}{20}{21}{35}+\mm{40t-21q}{12t-35q}{70t-6q}{21t-10q}.
\]
The first entry gives $n\equiv12q+24t\pmod{41}$, which makes all four entries integral. The determinant identities hold for either sign of $t,q$, and the strict leading margins absorb the signed offsets. Thus $(t,q)=\pm(1,p),\pm(p,1)$ supply the classes
\[
 i\equiv\pm(12p+24),\quad\pm(24p+12)\pmod{41}.
\]
Write $\|x\|_{41}$ for the absolute value of the least absolute residue of $x$. For each entry $a$ of the first row choose one prime $p>L$ with $p\equiv a\pmod{41}$ by Dirichlet's theorem.
\[
\begin{array}{c|rrrrrrrrrrr}
 a &20&8&3&12&36&10&35&6&33&21&38\\ \hline
 \|12a+24\|_{41} &18&3&19&4&5&20&7&14&10&11&12\\
 \|24a+12\|_{41} &0&1&2&13&15&6&9&8&16&17&19
\end{array}
\]
The last two rows cover every integer from $0$ to $20$, so the signs give all $41$ classes. Choose one placement on each class, then take the largest of the finitely many scale thresholds.

\paragraph{Uniformity.}
The reduction of Theorem~\ref{th:uniform} with $R=1$ ends in $[1,2]^4$. The only products of two entries in this box are $1,2,4$, so $ad-bc=1$ forces $ad=2$ and $bc=1$. The two possibilities differ by reflection across the other diagonal, and one is $M_*$. Reversing the reductions transports the family without changing its primes or scale threshold. Since the class contains $M_*$, both uniform bounds are optimal.
\end{proof}

\section*{Methodology}
\begingroup
\small
\subsection*{AI declaration}
Both authors used OpenAI Codex (including \texttt{gpt-6.3-astra} and GPT-6) throughout the research and writing. Codex proposed conjectures, developed the constructions and obstructions, and contributed the density argument and a sign correction in Proposition~\ref{prop:duke}. AI-assisted review led to Theorem~\ref{th:star}. Codex helped check the literature and wrote and revised proofs, Lean code, tests and manuscript text. The authors take responsibility for the results, references and presentation.

\subsection*{Formal verification and computational checks}
\texttt{Balanced.lean} proves Theorems~\ref{th:class} and~\ref{th:uniform}, Propositions~\ref{prop:no} and~\ref{prop:period}, and the reduction of Proposition~\ref{prop:duke} to \eqref{eq:tests}, including uniformity for fixed $R,p$. We compiled with \href{https://github.com/leanprover/lean4/releases/tag/v4.36.0}{Lean 4.36.0} and Mathlib \texttt{fc4f59e577fe} and replayed with \texttt{leanchecker}. The ancillary files include the lockfile and verification script.

Lean encodes $X=nF+C_i$ as $DX=nU+V_i$ with $D>0$ and integral matrices. It fixes $D,U$ before the cutoff and the class. For Proposition~\ref{prop:period} it proves that $jU=DV$ for some integral $V$ exactly when $s\mid j$.

\begin{center}
\small\renewcommand{\arraystretch}{1.16}
\begin{tabular}{@{}ll@{}}
\hline
Result & Selected declarations in \texttt{Balanced}\\
\hline
Theorems~\ref{th:class} and~\ref{th:uniform} & \texttt{classification}, \texttt{optimal}\\
Proposition~\ref{prop:no} & \texttt{Frame.obstruction}\\
Proposition~\ref{prop:duke}, test functions & \texttt{Forms.fromTests}\\
Proposition~\ref{prop:duke}, congruences and density & \texttt{Forms.correction}, \texttt{Forms.denseReturn}\\
Proposition~\ref{prop:duke}, matrix bounds & \texttt{Forms.pickCenter}, \texttt{Forms.strictScale}\\
Proposition~\ref{prop:duke}, conclusions & \texttt{Forms.prescribedDet}, \texttt{Forms.uniformDet}\\
Proposition~\ref{prop:period}, Smith coordinates & \texttt{Smith.imageInterval}, \texttt{Smith.kernelInterval}\\
Proposition~\ref{prop:period}, fixed base & \texttt{Prescribed.pointwise}, \texttt{Prescribed.clears}\\
Proposition~\ref{prop:period}, uniform bounds & \texttt{Prescribed.allBases}, \texttt{Prescribed.coherent}\\
Period $41$, existence & \texttt{Prescribed.attains41}\\
\hline
\end{tabular}
\end{center}

For Proposition~\ref{prop:duke}, \texttt{Forms.fromTests} derives \texttt{DukeOpen} from \texttt{DukeTests}, the test-function assumption \eqref{eq:tests}. Both final declarations explicitly take \texttt{DukeOpen} as input. The external equidistribution theorem \cite{ELMV} remains unformalized. No other result needs it. The full proof of Proposition~\ref{prop:period} uses the original columns, with separate checks of the Smith-coordinate calculations.

For Theorem~\ref{th:star}, Lean proves period-$41$ existence for $M_*$ only. The optimality argument, eleven-prime covering and uniform conclusion are paper proofs. Python tests check both prime placements, the form correspondence, content restoration, the closed box through $j=40$ and the signed covering.

\subsection*{Acknowledgements}
We thank the developers and maintainers of Lean and Mathlib for the tools and libraries used in the formal proofs. The public discussion of the matrix Goldbach problem motivated our study of equal prime determinants.
\endgroup

\end{document}